\documentclass[11pt,a4paper]{amsart}
\usepackage[T1]{fontenc}
\usepackage{amsmath,amssymb}
\usepackage{microtype}
\usepackage[margin=1in,bottom=0.94in]{geometry}
\usepackage{tikz}
\usepackage[unicode,hidelinks]{hyperref}
\newtheorem{theorem}{Theorem}[section]
\newtheorem{lemma}[theorem]{Lemma}
\newtheorem{proposition}[theorem]{Proposition}
\newtheorem{corollary}[theorem]{Corollary}
\theoremstyle{definition}

\theoremstyle{remark}

\newcommand{\Kminus}{K_7^{-}}

\title[Graphs with no \(K_7^{-}\) minor]{Every graph with no \(K_7^{-}\) minor is six-colourable}
\author{Cavit Erginsoy}
\email{cavit@erginsoy.com}
\date{3 December 2026}
\hypersetup{pdftitle={Every graph with no K7-minus minor is six-colourable},pdfauthor={Cavit Erginsoy}}

\begin{document}
\begin{abstract}
Let $K_7^{-}$ denote the graph obtained from $K_7$ by deleting one edge.
We prove that every graph with no $K_7^{-}$ minor is six-colourable,
settling a conjecture of Norin and Totschnig. The proof rests on sharp
edge-density bounds forcing a $K_7^{-}$ minor. In the class of
$4$-bilight graphs, $4n-7$ edges suffice for every $n\geq3$ and fail at
$4n-8$ for every $n\geq8$; in particular, this settles a conjecture of
Dvo\v r\'ak, Norin and Rahman for five-connected graphs with five edges
to spare. Among five-connected graphs on $n\geq6$ vertices, $4n-8$ edges
force a $K_7^{-}$ minor unless the graph is isomorphic to $K_{2,2,2,2}$,
and the maximum number of edges in any other five-connected
$K_7^{-}$-minor-free graph is $4n-9$, attained at every order by
$K_3\vee C_{n-3}$. The argument combines a five-rooted density theorem
producing two additional branch sets with at most one missing adjacency
with a global elimination of degree-five vertices and five-vertex cuts.
\end{abstract}
\maketitle

\section{Introduction}
All graphs in this paper are finite and simple. Hadwiger's conjecture
asserts that every graph with no $K_t$ minor is $(t-1)$-colourable.
Although the conjecture has recently been disproved for sufficiently large
$t$ via graphs of independence number two~\cite{OpenAI2026}, it holds for
$t\leq6$, culminating in the theorem of Robertson, Seymour and
Thomas~\cite{RST1993} for $t=6$, and remains open for $t=7$ (where every
counterexample must have $\alpha(G)\geq3$~\cite[Remark~1.7]{Bosse2019}).
Recent progress toward $t=7$ has established six-colourability when proper
spanning subgraphs of $K_7$ are excluded as minors: Norin and
Totschnig~\cite{NT2025} proved that every graph with no $K_7^{\vee}$ minor
($K_7$ minus two incident edges) is six-colourable, and Dvo\v r\'ak, Norin
and Rahman~\cite{DNR2026} proved the analogous theorem for $K_7^{=}$
($K_7$ minus two independent edges).

Write $\Kminus$ for $K_7$ with one edge deleted. We establish the common
strengthening of both results, posed as Conjecture~21 by Norin and
Totschnig~\cite{NT2025}.

\begin{theorem}\label{thm:colour}
Every graph with no $\Kminus$ minor is six-colourable.
\end{theorem}

By the critical-graph reduction of Dvo\v r\'ak, Norin and
Rahman~\cite[Theorem~1.6]{DNR2026}, any minor-minimal non-six-colourable
graph with no $\Kminus$ minor is seven-connected and has at least $4n-2$
edges. Dvo\v r\'ak, Norin and
Rahman conjectured that $4n-2$ edges already force a $\Kminus$ minor in
every five-connected graph on $n\geq6$ vertices~\cite[Conjecture~1.5]{DNR2026}.
Working in their broader class of $4$-bilight graphs (defined in
Section~\ref{sec:preliminaries} and containing all five-connected graphs),
we prove in Theorem~\ref{thm:bilight} that $4n-7$ edges force a $\Kminus$
minor for every $n\geq3$, settling~\cite[Conjecture~1.5]{DNR2026} with
five edges to spare, while attaching independent vertices of degree four
to a four-clique of $K_{2,2,2,2}$ gives $4$-bilight graphs with $4n-8$
edges and no $\Kminus$ minor for every $n\geq8$. When five-connectivity
is imposed, four-vertex cuts are excluded, lowering the threshold by one
further edge to $4n-8$ with $K_{2,2,2,2}$ ($24$ edges on eight vertices)
as the sole exception.

\begin{theorem}\label{eq:five-connected-theorem}
Every five-connected graph on $n\geq6$ vertices with at least $4n-8$
edges contains a $\Kminus$ minor or is isomorphic to $K_{2,2,2,2}$.
Among five-connected graphs on $n\geq6$ vertices not isomorphic to
$K_{2,2,2,2}$ and with no $\Kminus$ minor, the maximum number of edges
is $4n-9$, attained at every order by $K_3\vee C_{n-3}$.
\end{theorem}

Theorem~\ref{eq:five-connected-theorem} lies just one edge above the sharp
five-connected threshold for $K_7^{=}$: settling~\cite[Conjecture~1.4]{DNR2026},
Chang, Deng, Tang and Yang~\cite[Theorem~1.1]{CDTY2026} showed that
$4n-9$ edges force a $K_7^{=}$ minor in every five-connected graph on
$n\geq7$ vertices. Indeed, contracting one edge of $K_{2,2,2,2}$ or
partitioning $C_{n-3}$ ($n\geq7$) into four consecutive nonempty arcs in
$K_3\vee C_{n-3}$ produces $K_7^{=}$, whereas both graphs avoid $\Kminus$.
At the same time, $\Kminus$ marks the natural limit of $4n-O(1)$ extremal
methods toward Hadwiger's conjecture for $K_7$: joining an edge to a
five-connected planar triangulation yields seven-connected $K_7$-minor-free
graphs with $5n-15$ edges, so Theorem~\ref{thm:colour} does not settle the
case $t=7$.

\emph{Note on independent work.} Independently and simultaneously on arXiv
(following our 21~September~2026 preprint of Theorem~\ref{thm:colour} and
1~December~2026 deposit on Zenodo,
\href{https://doi.org/10.5281/zenodo.24720654}{\mbox{10.5281/zenodo.24720654}}),
Kawarabayashi and Simon~\cite{KS2026} obtained Theorems~\ref{thm:colour}
and~\ref{eq:five-connected-theorem} via~\cite{CDTY2026} and
five-separation orientations, also showing that every $\Kminus$-minor-free
$4$-bilight graph with $4n-8$ edges contains an induced $K_{2,2,2,2}$.

Our proofs build on the rooted-density and reducible-fragment machinery of
Dvo\v r\'ak~\cite{Dvorak2026} and Dvo\v r\'ak, Norin and
Rahman~\cite{DNR2026}, which at sufficient density yields five
prescribed-root branch sets and two nonroot helpers missing at most two of
their eleven incident adjacencies~\cite[Theorem~2.9]{DNR2026}. Two missing
helper adjacencies do not suffice for $\Kminus$ even when the five root
branch sets form a clique. In Section~\ref{sec:helper} we prove
Theorem~\ref{thm:helper}, also obtained independently by Chang, Deng, Tang
and Yang~\cite[Theorem~3.3]{CDTY2026}, reducing the defect to at most one
missing helper adjacency whenever the rooted four-density is at least two,
via a rooted-star lemma and an application of Mader's atom
theorem~\cite{KS2017} in an auxiliary clique-padded graph.

To pass from the rooted helper theorem to the unrooted $4$-bilight bound
(Sections~\ref{sec:global-terminal}--\ref{sec:global-orientations}), we
must supply all ten adjacencies among the five root branch sets across
each five-separation while eliminating sides of rooted density at most one.
At $4n-7$ edges, split-offs and quasi-five-connected contractions exclude
degree-five vertices, after which a crossing-cut contradiction on minimal
low-density fragments forces six-connectivity; the remaining degree-six
and degree-seven cases follow from the two-paths theorem~\cite{RST1993,NT2025}
and an elementary nine-vertex classification (Appendix~\ref{sec:finite}).
At the five-connected threshold $4n-8$ (Section~\ref{sec:five-equality}),
two balanced five-cuts escape Dvo\v r\'ak's rooted target table and
minimum degree five can no longer be ruled out beforehand; we resolve the
balanced cuts by substituting $K_5-f$ across a preserved two-path linkage,
and resolve degree five by using high-gain contractions into Theorem~\ref{thm:bilight}
either to exhibit a four-vertex diamond yielding $K_7$ or to force every
degree-five neighbourhood to have maximum degree at most one.

\section{Preliminaries}\label{sec:preliminaries}

\subsection{Minors, densities and small graphs}
For a graph $G$, write $v(G)=|V(G)|$, $e(G)=|E(G)|$ and $\rho(G)=e(G)-4v(G)$.
An \emph{$H$-minor model} in $G$ is a family of pairwise disjoint, nonempty
connected \emph{branch sets} $(B_h)_{h\in V(H)}$ in $V(G)$ such that $B_h$
and $B_{h'}$ are adjacent whenever $hh'\in E(H)$. A \emph{$k$-rooted graph}
$(G,X)$ is a graph $G$ together with a root set $X\subseteq V(G)$ of size $k$;
a \emph{rooted model} places the roots of $X$ into distinct prescribed branch
sets (we allow $X=\varnothing$, whose rooted clique $K_0$ is the empty model).
Throughout our minimum-counterexample arguments we minimise $(v(G),e(G))$
lexicographically, lifting minor models from quotients by replacing each
contracted vertex with its fixed connected preimage.

For a nonempty set $Y\subseteq V(G)$, we call $Y$ a \emph{fragment},
$N_G(Y)$ its \emph{boundary}, and $V(G)\setminus(Y\cup N_G(Y))$ its
\emph{opposite side}; $Y$ is \emph{proper} if its opposite side is nonempty,
and is a \emph{five-fragment} if $|N_G(Y)|=5$. Set
\[
 \rho_G(Y)=e(G[Y])+e_G(Y,N_G(Y))-4|Y|.
\]
In a rooted graph $(G,X)$, fragments are required to be disjoint from $X$,
and the \emph{rooted four-density} is
\[
 \rho_4(G,X)=e(G)-e(G[X])-4|V(G)\setminus X|,
\]
so that $\rho_4(G[Y\cup N_G(Y)],N_G(Y))=\rho_G(Y)$. We say that $(G,X)$ is
\emph{$4$-light} if $\rho_G(Y)\leq0$ for every root-free fragment $Y$ with
$|N_G(Y)|<|X|$, and \emph{internally $k$-connected} if $|N_G(Y)|\geq k$ for
every nonempty $Y\subseteq V(G)\setminus X$. Two disjoint, nonadjacent
fragments form a \emph{bifragment}, which is \emph{dense} if both fragments
have positive density. An unrooted graph is \emph{$4$-bilight} if it contains
no dense bifragment whose two boundaries each have order at most four. Every
five-connected graph is $4$-bilight.

\begin{theorem}\label{thm:bilight}
Every $4$-bilight graph $G$ with $v(G)\geq3$ and $e(G)\geq4v(G)-7$ contains
a $\Kminus$ minor. For every $n\geq8$, there exists a $4$-bilight graph on
$n$ vertices with $4n-8$ edges and no $\Kminus$ minor.
\end{theorem}

A \emph{separation} of $G$ is a pair $(A,B)$ with $A\cup B=V(G)$ and no edge
between $A\setminus B$ and $B\setminus A$; it has \emph{order} $|A\cap B|$ and
is \emph{proper} if $A\setminus B$ and $B\setminus A$ are nonempty. In a rooted
graph $(G,X)$, a \emph{root separation} additionally satisfies $X\subseteq A$,
with right-hand side $(G[B],A\cap B)$.

We record the characterisation of dense graphs of order at most eight and a
standard five-cut connectivity criterion used repeatedly below.

\begin{lemma}\label{eq:eight}
Every graph on $n\in\{7,8\}$ vertices with at least $4n-7$ edges contains a
$\Kminus$ minor. An eight-vertex graph with $24$ edges has no $\Kminus$ minor
if and only if the nonisolated vertices of its complement induce $4K_2$
(yielding $K_{2,2,2,2}$) or $C_4$ (yielding $K_4\vee 2K_2$); only the former
is five-connected.
\end{lemma}

\begin{proof}
At $n=7$ the bound forces $K_7$. Let $G$ have eight vertices and let $D$ be
its complement. If $e(D)\leq1$, deleting a vertex leaves at most one nonedge;
if $2\leq e(D)\leq3$, either two edges of $D$ share an end (deleting it leaves
at most one nonedge) or $D$ is a matching and contracting an edge of $G$
between distinct edges of $D$ leaves at most one nonedge on seven branch sets.

Suppose now that $e(D)=4$. Deleting a vertex of degree at least three in $D$
again leaves at most one nonedge, so assume $\Delta(D)\leq2$. If $D$ has at
least two nontrivial components and one contains a vertex $u$ of degree two,
contracting $u$ with an endpoint $w$ of another component (adjacent to $u$ in
$G$, with $N_D(u)\cap N_D(w)=\varnothing$) removes at least three edges of $D$.
If $D$ has a single nontrivial component, it is $C_4$ or a five-vertex path
$x_1\cdots x_5$; in the latter case, contracting $x_2x_4$ in $G$ leaves only
the nonedge to $x_3$. This leaves $4K_2$ and $C_4$ (plus isolates).

In $K_{2,2,2,2}$ (six-connected), seven singleton branch sets miss three
edges, while a model using all eight vertices merges one adjacent pair across
two parts and still misses the two untouched parts. In $K_4\vee 2K_2$, the
$K_4$ is a four-cut, and any seven-bag model places at least three connected
branch sets inside $2K_2$, spanning at most one edge whereas every three
vertices of $\Kminus$ span at least two.
\end{proof}

\begin{lemma}\label{lem:cut-five-conn}
Let $S$ be a five-vertex set in a graph $J$ with $B=V(J)\setminus S\neq\varnothing$
such that $(J,S)$ is internally five-connected. Then $J$ is five-connected in
each of the following cases:
\begin{enumerate}
\item $J[S]$ is complete;
\item $J[S]=K_5-xy$, and $J$ contains two internally disjoint $x$--$y$ paths
with interiors in $B$;
\item the complement of $J[S]$ is a matching, and $B$ contains a vertex $v$
complete to $S$ such that $B\setminus\{v\}\neq\varnothing$ and $(J-v,S)$ is
internally five-connected.
\end{enumerate}
\end{lemma}

\begin{proof}
Let $Z\subseteq V(J)$ have $|Z|\leq4$. In (1) and (2), internal
five-connectivity ensures that every component of $J-Z$ meets $S\setminus Z$.
In (1), $S\setminus Z$ is a clique. In (2), $J[S\setminus Z]$ is connected
unless $S\setminus Z=\{x,y\}$, in which case $|Z\cap S|=3$, so $|Z\cap B|\leq1$
and one of the two $x$--$y$ paths survives in $J-Z$. In (3), every component
of $(J-v)-Z$ meets $S\setminus Z$; if $v\notin Z$ then $v$ joins all of
$S\setminus Z$, while if $v\in Z$ then either $|S\setminus Z|\geq3$ (making
$J[S\setminus Z]$ connected under the matching condition) or
$|S\setminus Z|=2$ and $Z\cap(B\setminus\{v\})=\varnothing$, so any component
of $B\setminus\{v\}$ sees all five roots of $S$ and joins the surviving pair.
\end{proof}

\subsection{Rooted density theorems and reducible fragments}
Let $\mathcal S_{5,j}$ be the class of five-vertex graphs with at most $j$
edges, and let $\mathcal S_{5,4}^{-}$ omit $K_3\mathbin{\dot\cup}K_2$ from
$\mathcal S_{5,4}$. We use Dvo\v r\'ak's rooted extremal
theorem~\cite[Theorem~4]{Dvorak2026}, reproduced in~\cite[Theorem~2.6]{DNR2026}.

\begin{theorem}\label{thm:rooted-targets}
If $(G,X)$ is a $4$-light five-rooted graph with $t=\rho_4(G,X)$, then $G$
contains a rooted model of every labelled graph in $\mathcal T_t$ (with each
target vertex assigned to a prescribed root), where
\[
\renewcommand{\arraystretch}{1.25}
\setlength{\arraycolsep}{6pt}
\begin{array}{c|cccccccc}
t&\leq0&1&2&3&4&5&6&\geq7\\ \hline
\mathcal T_t&\mathcal S_{5,0}&\mathcal S_{5,1}&\mathcal S_{5,3}&
\mathcal S_{5,4}^{-}&\mathcal S_{5,6}&\mathcal S_{5,8}&
\mathcal S_{5,9}&\mathcal S_{5,10}
\end{array}
\]
\end{theorem}

Retaining existing edges of $G[X]$ immediately yields the rooted clique bound.

\begin{corollary}[{\cite[Lemma~5.6]{DNR2026}}]\label{thm:rooted-clique}
If $(G,X)$ is a $4$-light five-rooted graph, $m=10-e(G[X])$ and
$\rho_4(G,X)\geq\lceil(m+3)/2\rceil$, then $G$ has a rooted $K_5$ minor.
\end{corollary}

A \emph{dart} has four roots spanning a three-vertex path plus an isolated
root, together with one nonroot adjacent to all four roots. A fragment $Y$
with boundary $S$ of order at most four is \emph{reducible} if $\rho_G(Y)\leq0$
and $(G[Y\cup S],S)$ contains either a rooted clique on $S$, or a rooted dart
when $|S|=4$ and $|Y|\geq2$; in an unrooted graph we also require
$|V(G)\setminus Y|\geq3$. Replacing $Y$ by such a clique or dart strictly
decreases $v(G)$.

\begin{lemma}[{\cite[Lemma~3.3]{DNR2026}}]\label{lem:reduction}
Replacing an inclusion-maximal reducible fragment preserves $4$-bilightness
and does not decrease $\rho$ in an unrooted $4$-bilight graph; in a $4$-light
five-rooted graph, it preserves $4$-lightness, does not decrease $\rho_4$, and
retains all original roots in distinct branch sets.
\end{lemma}

Following~\cite{DNR2026}, we also use two five-rooted patterns with five
independent roots and two nonroots: in the first, the two nonroots are
adjacent and miss at most one (and distinct) roots; in the second ($K_{2,5}$),
the two nonroots are nonadjacent and complete to all five roots. By
\cite[Observation~4.1]{DNR2026}, restricting either pattern to any nonempty
proper subset $Z$ of its roots yields a rooted clique if $|Z|\leq3$ and a
rooted dart if $|Z|=4$. Moreover, by the root-forgetting observation
\cite[Observation~5.2]{DNR2026}, if $(G,X)$ is $4$-light with $|X|\leq4$ and
$\rho_4(G,X)\leq0$, then $(G,X')$ remains $4$-light with $\rho_4(G,X')\leq0$
for every $X'\subseteq X$.

\begin{lemma}[{\cite[Corollary~4.2]{DNR2026}}]\label{lem:extraction}
Let $(G,X)$ be $4$-light with $|X|\leq4$ and $\rho_4(G,X)\leq0$. If a root
five-separation $(A,B)$ has right-hand side containing either of the two
patterns above, then $(G,X)$ has a reducible fragment $Y$ containing
$B\setminus A$.
\end{lemma}

\section{Local rooted constructions}

We prepare three small-order rooted minor lemmas (needed in particular on
fragments of nonpositive density, where positive-density theorems do not
apply) together with a local quasi-five-connectivity lemma. The first
strengthens~\cite[Lemma~4.10]{DNR2026} when a subset of roots is independent.

\begin{lemma}[Rooted star]\label{lem:star}
Let $Z\subseteq V(H)$ have size $k$, and let $X\subsetneq Z$ be independent.
If $|V(H)|+|X|\le 2k-1$, $d_H(v)\ge k-1$ for all $v\notin X$, and
$d_H(x)\ge k-|X|$ for all $x\in X$, then for some $z\in Z\setminus X$ the set
$(V(H)\setminus Z)\cup\{z\}$ is connected and adjacent to every vertex of
$Z\setminus\{z\}$.
\end{lemma}

\begin{proof}
Put $T=V(H)\setminus Z$. Every component $D$ of $H[T]$ has vertices of degree
at least $k-|D|$ into $Z$, so $D$ misses at most $|D|$ vertices of $Z$. Summing
over components misses at most $|T|\le k-1-|X|$ vertices of $Z$, leaving some
$z\in Z\setminus X$ adjacent to every component of $H[T]$; thus $T\cup\{z\}$
is connected (including when $T=\varnothing$). Any $r\in Z\setminus\{z\}$ with
no neighbour in $T$ is adjacent to $z$: for $r\notin X$ because $d_H(r)\ge k-1$,
and for $r\in X$ because $X$ is independent and $d_H(r)\ge k-|X|=|Z\setminus X|$.
\end{proof}

\begin{lemma}[Rooted triangle]\label{lem:triangle}
Let $(R,S)$ be internally three-connected with $|S|=3$. If $R-S$ is nonempty
and connected, every root has a neighbour outside $S$, and every nonroot has
degree at least four, then $(R,S)$ contains a rooted triangle minor.
\end{lemma}

\begin{proof}
Any three distinct vertices $a,b,c$ of a two-connected graph admit a rooted
triangle minor: a cycle through $a,b$ together with a two-fan from $c$ (if
$c$ is off the cycle) forms either a cycle through $a,b,c$ or a theta whose
three internally disjoint paths contain $a,b,c$ separately. Assigning the
two poles of the theta to the $a$- and $b$-paths gives three pairwise
adjacent connected branch sets.

Consider the block-cut tree of $R$, mapping each root to its cutvertex node
if it is a cutvertex and to its unique block otherwise. If the median of
the three root nodes is a block, the three disjoint root paths into that
two-connected block lift a rooted triangle minor on their attachments.
If the median is a cutvertex $c$, each component of $R-c$ contains at most
one root; internal three-connectivity then forces every component of $R-c$
to contain no nonroots, leaving $c$ as the sole nonroot and contradicting
$d_R(c)\ge4$.
\end{proof}

To construct a rooted dart on four independent roots $Z$ in a four-rooted
graph $(F,Z)$, we use the terminal step from the proof
of~\cite[Lemma~3.1]{DNR2026} (which requires no density hypothesis): if $T$
is a tree in $F$ with leaf set $Z$ chosen to minimise the distance between
its two branching vertices $v_1,v_2$ (possibly $v_1=v_2$), then $(F,Z)$
contains a rooted dart unless $\{v_1,v_2\}$ separates two roots of $Z$ from
the other two.

\begin{lemma}[Rooted dart]\label{lem:dart}
Every internally four-connected four-rooted graph $(F,Z)$ with at least two
nonroots and nonroot minimum degree at least five contains a rooted dart.
\end{lemma}

\begin{proof}
We induct on $|V(F)|$, deleting all edges inside $Z$ without affecting nonroot
degrees or internal four-connectivity. For any partition of $Z$ into two pairs,
Menger's theorem supplies two disjoint paths between the pairs: otherwise a
cut of size at most one together with either pair would bound a nonempty
nonroot shore by at most three vertices, contradicting internal
four-connectivity and $|V(F)\setminus Z|\ge2$.

Each component of $F-Z$ sees all four roots and thus contains a tree with leaf
set $Z$. Choose one minimising the distance between its branching vertices
$v_1,v_2$. Since a one-vertex separation between root pairs is impossible,
$(F,Z)$ has a rooted dart unless $v_1\neq v_2$ and $F$ admits a separation
$(B_1,B_2)$ with $B_1\cap B_2=\{v_1,v_2\}$ and $|Z\cap B_1|=|Z\cap B_2|=2$.

Put $Z_i=(Z\cap B_i)\cup\{v_1,v_2\}$ and $W_i=B_i\setminus Z_i$. If
$W_1=W_2=\varnothing$, then $d_F(v_i)\ge5$ makes $v_1,v_2$ adjacent to each
other and complete to $Z$, so $\{v_1\}$ as helper and $v_2$ absorbed into a
root yield a rooted dart. Otherwise some $W_i$ is nonempty; then $|W_i|\ge2$
by the nonroot degree bound, and since $N_F(W_i)\subseteq Z_i$ the smaller
instance $(F[B_i],Z_i)$ remains internally four-connected, so induction gives
a $Z_i$-rooted dart. Taking two disjoint paths in $F$ between $Z\cap B_1$ and
$Z\cap B_2$, their terminal segments from their last visits to $\{v_1,v_2\}$
into $Z\setminus B_i$ extend the branch sets at $v_1,v_2$ to the two opposite
roots.
\end{proof}

A graph is \emph{quasi-five-connected} if it is four-connected and has no
four-separation with at least two vertices in each open side; every
quasi-five-connected graph is $4$-bilight. The next lemma adapts the crossing
count of~\cite[Lemma~1]{Kou2025} without contraction-criticality.

\begin{lemma}\label{lem:quasi}
Let $Q$ be five-connected, and let $A$ be a five-fragment with boundary
$S=N_Q(A)$, $|A|\ge3$, and $|V(Q)\setminus(A\cup S)|\ge2$. If $x\in S$ has a
unique neighbour $a$ in $A$, then $Q/xa$ is quasi-five-connected.
\end{lemma}

\begin{proof}
The contraction $Q/xa$ is four-connected, and any four-separation with open
sides of size at least two lifts to a five-cut $T$ of $Q$ containing $x$ and
$a$ whose complement partitions into $B,D$ with $|B|,|D|\ge2$. Set
$C=V(Q)\setminus(A\cup S)$ and write $p=|A\cap T|$, $r=|C\cap T|$,
$s=|S\cap T|\ge1$, $u=|S\cap B|$, and $w=|S\cap D|$, so $p+r+s=u+w+s=5$.

If $A\cap B\neq\varnothing$, its boundary lies in
$(A\cap T)\cup(S\cap T)\cup(S\cap B)$ and omits $x$ (since $a\in T$), so
five-connectivity gives $p+s+u\ge6$, hence $p>w$ and $u>r$. Then
$|N_Q(C\cap D)|\le r+s+w=5+r-u<5$, forcing $C\cap D=\varnothing$.
Symmetrically, $A\cap D\neq\varnothing$ forces $p>u$, $w>r$ and
$C\cap B=\varnothing$. Thus both $A$-corners cannot be nonempty, else
$C\subseteq T$ gives $r\ge2$ and $u+w\ge2r+2\ge6>5-s$. If both $A$-corners
are empty, then $p=|A|\ge3$ and $r\le1$; since $|C|\ge2$, one $C$-corner (say
$C\cap B$) is nonempty, giving $r+s+u\ge5$, so $u\ge p\ge3$, $w\le1$ and
$C\cap D=\varnothing$, contradicting $|D|\ge2$. Finally, if only $A\cap B$ is
nonempty, then $D=S\cap D$ gives $w\ge2$, so $p>w$ yields $r\le1$, and
$|N_Q(C\cap B)|\le r+s+u=5+r-w\le4$ forces $C\cap B=\varnothing$, contradicting
$|C|\ge2$.
\end{proof}

\section{The rooted theorem}\label{sec:helper}

A five-rooted graph $(G,X)$ has the \emph{helper property} if it admits five
branch sets at the prescribed roots together with two nonempty connected
root-free helper branch sets, all pairwise disjoint, realising at least ten of
the eleven possible helper--root and helper--helper adjacencies (no root--root
adjacencies are required). The next theorem was also obtained independently
in~\cite[Theorem~3.3]{CDTY2026} (whose initial reductions~\cite[Lemmas~3.5--3.6]{CDTY2026}
parallel Lemma~\ref{rh:basic}); we finish via degree-five elimination and
Mader's atom theorem.

\begin{theorem}\label{thm:helper}
Every $4$-light five-rooted graph $(G,X)$ with $\rho_4(G,X)\ge2$ has the
helper property.
\end{theorem}

\subsection{Minimum-counterexample reductions}
Suppose Theorem~\ref{thm:helper} fails, and choose a counterexample $(G,X)$
minimising $(v(G),e(G))$ lexicographically. Note the five-root analogue of
Lemma~\ref{lem:extraction}~\cite[Observation~4.1 and Corollary~4.2]{DNR2026}:
whenever a root-free region $U$ carries a helper-property model on a
five-vertex boundary $S$ (or two adjacent helpers complete to all branch sets
on a boundary $S$ of size at least five), either five disjoint paths from $X$
to $S$ outside $U$ extend the model to $X$, or Menger's theorem yields an
isolating separator of order $k\le4$ linked to $k$ boundary branch sets.
Restricting the helper model to those $k$ branch sets gives a rooted $K_k$ for
$k\le3$ and a rooted dart for $k=4$; if the isolated root-free interior has
nonpositive density, it is therefore a reducible fragment of $(G,X)$ containing
both helpers.

\begin{lemma}\label{rh:basic}
The minimum counterexample $(G,X)$ satisfies:
\begin{enumerate}
\item $X$ is independent and $(G,X)$ has no reducible root-free fragment;
\item $\rho_G(Y)\le1$ for every proper root-free five-fragment $Y$;
\item $G-X$ is connected, $|N_G(z)\cap X|\le3$ for every $z\notin X$, and
$d_G(x)\ge2$ for every $x\in X$;
\item $\rho_4(G,X)=2$.
\end{enumerate}
\end{lemma}

\begin{proof}
Deleting edges inside $X$ preserves $4$-lightness, $\rho_4(G,X)$ and absence of
a helper model, while Lemma~\ref{lem:reduction} rules out reducible fragments,
giving (1). For (2), if a proper root-free five-fragment $Y$ had $\rho_G(Y)\ge2$,
then $(G[Y\cup N_G(Y)],N_G(Y))$ would be a smaller $4$-light instance and its
helper model would either extend to $X$ or produce a reducible fragment by the
five-root isolator observation above, contradicting (1).

For (3), the component densities of $G-X$ sum to $\rho_4(G,X)\ge2$. Every
positive-density component sees every root of $X$ by $4$-lightness; two such
components would immediately serve as helpers missing only their mutual edge,
and any nonpositive component alongside a single component of density at least
two would violate (2). Thus $G-X$ is connected with $N_G(G-X)=X$. If some
$z\notin X$ saw $d\ge4$ roots, the components $Q_i$ of $G-(X\cup\{z\})$ would
satisfy $\sum_i\rho_G(Q_i)=\rho_4(G,X)+4-d$. For $d=5$, $\{z\}$ and a positive
component $Q_i$ give adjacent helpers with at least ten contacts. For $d=4$, let
$x$ be the root missed by $z$; if no positive $Q_i$ sees all five roots, every
positive $Q_i$ sees four roots and has $\rho_G(Q_i)=1$ by (2), so at least two
components have positive density. Pairing a component $R$ seeing $x$ with a
distinct positive component $Q$ gives adjacent helpers $\{z\}\cup R$ and $Q$
with five and four root contacts, respectively. Next, if some $x\in X$ had a
unique neighbour $v$, rerooting $G-x$ at $(X\setminus\{x\})\cup\{v\}$ would
give density $\rho_4(G,X)+4-|N_G(v)\cap X|\ge3$, making $V(G)\setminus(X\cup\{v\})$
a proper five-fragment violating (2).

Finally, if $\rho_4(G,X)\ge3$, deleting an edge incident with a nonroot leaves
density at least two, so minimality yields a positive root-free set $Y$ whose
boundary grows from four to five on restoring the edge, giving $\rho_G(Y)\ge2$.
By (2), $Y\cup N_G(Y)=V(G)$ and $N_G(Y)=X$, so the restored root endpoint had
degree one, contradicting (3).
\end{proof}

\begin{lemma}\label{rh:internal}
Every nonroot has degree at least five, and $(G,X)$ is internally
five-connected.
\end{lemma}

\begin{proof}
If $v\notin X$ had $d_G(v)\le4$, then $\rho_4(G-v,X)\ge2$, and any root-free set
$Y$ violating $4$-lightness in $G-v$ would gain $v$ in its boundary and reach
$\rho_G(Y)\ge2$ in $G$; since $v\notin X$, $N_G(Y)\neq X$, contradicting
Lemma~\ref{rh:basic}(2). If internal five-connectivity failed, a connected
root-free set $Y$ of minimum boundary size $k\le4$ would induce an internally
$k$-connected side $(G[Y\cup N_G(Y)],N_G(Y))$ of nonpositive density retaining
all nonroot degrees; it is reducible directly for $k\le2$, by
Lemma~\ref{lem:triangle} for $k=3$, and by Lemma~\ref{lem:dart} for $k=4$
(where $\delta\ge5$ forces $|Y|\ge2$), contradicting Lemma~\ref{rh:basic}(1).
\end{proof}

Let $Q_0=G+K_X$ be obtained by completing $X$ to a clique; $Q_0$ is
five-connected by Lemma~\ref{rh:internal}. For an edge $e$ of $G$ with at least
one nonroot end, write $t(e)$ for the number of common neighbours of its ends in
$Q_0$. Contracting $e$ gives
\begin{equation}\label{rh:contract-density}
 \rho_4(G/e,X_e)=2+3-t(e),
\end{equation}
where $X_e$ is the natural image of $X$.

\begin{lemma}\label{rh:blocker}
If $e=uv\in E(G)$ has a nonroot end and $t(e)\le3$, there exists a proper
root-free five-fragment $Y$ with $\{u,v\}\subseteq N_G(Y)$, $\rho_G(Y)=1$, and
$Y\cap N_G(u)\cap N_G(v)=\varnothing$.
\end{lemma}

\begin{proof}
By~\eqref{rh:contract-density} and minimality, $G/e$ contains a positive
root-free fragment $Y$ of boundary at most four. In $G$, $Y$ cannot avoid the
contracted ends (by $4$-lightness) and cannot contain them (as the preimage
would remain root-free of boundary at most four), so the merged vertex lies on
its boundary. Thus $|N_G(Y)|=5$, $Y$ is proper since $N_G(Y)\neq X$, and
$1\ge\rho_G(Y)=\rho_{G/e}(Y)+|Y\cap N_G(u)\cap N_G(v)|$ by
Lemma~\ref{rh:basic}(2), forcing $\rho_G(Y)=1$ and no common neighbour in $Y$.
\end{proof}

\begin{lemma}\label{rh:five-edge}
No two adjacent degree-five nonroots share three common neighbours.
\end{lemma}

\begin{proof}
Suppose adjacent degree-five nonroots $p,q$ share a three-element set $A$ of
common neighbours and have private neighbours $u\in N_G(p)$ and $v\in N_G(q)$.
Applying Lemma~\ref{rh:blocker} to $pq$ yields a proper root-free fragment $T$
with $\rho_G(T)=1$, $T\cap A=\varnothing$, and $N_G(T)=\{p,q\}\cup D$ ($|D|=3$);
since $p$ and $q$ each meet $T$, we have $u,v\in T$ (so $u,v\notin X$).

Reroot $R=G[T\cup D]$ at $Z=\{u,v\}\cup D$. Every subset of $T\setminus\{u,v\}$
retains its neighbours and incident edges from $G$, so $(R,Z)$ is $4$-light.
With $a_0=e_G(\{u,v\},D)$ and $\delta=e(G[\{u,v\}])$, we have
\[
 \rho_4(R,Z)=(4|T|+1-2-\delta-a_0)-4(|T|-2)=7-\delta-a_0,
\]
which equals the number $m\in\{0,\ldots,7\}$ of edges missing among $uv$ and
the six pairs between $\{u,v\}$ and $D$. Since $\mathcal T_m$ in
Theorem~\ref{thm:rooted-targets} contains every $m$-edge graph on five
vertices (the sole exception at $m=3$ having four edges), $(R,Z)$ realises all
$m$ missing edges simultaneously. Appending $p$ to the $u$-bag and $q$ to the
$v$-bag produces adjacent root-free helpers inside $U=T\cup\{p,q\}$ complete to
the $|A\cup D|\geq5$ branch sets at $N_G(U)=A\cup D$ (retaining the $D$-bags
and taking $A\setminus D$ as singletons). Applying the five-root isolator observation to
$U$ contradicts Lemma~\ref{rh:basic}(1).
\end{proof}

\subsection{Eliminating degree five and finding an atom}

\begin{lemma}\label{rh:quasi-light}
If $u,v\notin X$ and $Q_0/uv$ is quasi-five-connected, then $(G/uv,X)$ is
$4$-light.
\end{lemma}

\begin{proof}
Every root $x\in X$ has $d_G(x)\ge2$ by Lemma~\ref{rh:basic}(3), so $x$ retains
at least one nonroot neighbour and four clique neighbours in $Q_0/uv$, giving
$d_{Q_0/uv}(x)\ge5$. Any root-free set $Y$ in $G/uv$ with boundary at most four
has a nonempty opposite side (containing a root), so quasi-five-connectivity
forces boundary four and a singleton open side; the singleton cannot be a root
(since $d_{Q_0/uv}(x)\ge5$), so $|Y|=1$ and $\rho_{G/uv}(Y)=4-4=0$.
\end{proof}

\begin{lemma}\label{rh:degree-six}
Every nonroot of $G$ has degree at least six.
\end{lemma}

\begin{proof}
Suppose $v\notin X$ has $d_G(v)=5$. If $Q_0[N_G(v)]$ is complete, Menger's
theorem gives five disjoint paths in $G-v$ from $X$ to $N_G(v)$ (trivial on
$X\cap N_G(v)$). Choosing $z\in N_G(v)\setminus X$ (which exists since
$|N_G(v)\cap X|\le3$), $\{v\}$ and $\{z\}$ as helpers together with the four
other paths and the $z$-path minus $z$ realise ten helper contacts in $G$.

Otherwise pick a nonedge $ab$ of $Q_0[N_G(v)]$ (so not both $a,b$ lie in $X$)
and form the minor $H=G-v+ab$, which satisfies $\rho_4(H,X)=2$. By minimality,
$H$ contains a positive root-free set $Y$ with $|N_H(Y)|\le4$. Put
$k=e_G(\{v\},Y)$, and let $c=1$ if $\{a,b\}\cap Y\neq\varnothing$ and $c=0$
otherwise. Internal five-connectivity and Lemma~\ref{rh:basic}(2) give
$|N_G(Y)|=5$, $k\ge1$, and
\[
 1\ge\rho_G(Y)=\rho_H(Y)+k-c\ge1+k-c,
\]
forcing $\rho_G(Y)=\rho_H(Y)=k=c=1$. Relabelling $a,b$ if necessary,
$a\notin X$ is the unique neighbour of $v$ in $Y$, and
$b\in N_G(Y)\setminus\{v\}$. Now $|Y|\ge2$ (else $ab\in E(G)$), and
$|Y|\neq2$ by Lemma~\ref{rh:five-edge}, so $|Y|\ge3$. Its opposite side in
$Q_0$ has at least two vertices, since a singleton opposite side would be a
root $z\in X$ with $N_{Q_0}(z)=(X\setminus\{z\})\cup\{v\}$, contradicting
$d_G(z)\ge2$. Thus $Q_0/va$ is quasi-five-connected by Lemma~\ref{lem:quasi},
$(G/va,X)$ is $4$-light by Lemma~\ref{rh:quasi-light}, and $t(va)\le3$ since
$a$ misses $b$, contradicting minimality via~\eqref{rh:contract-density}.
\end{proof}

Let $E_0$ be the set of edges $e\in E(G)$ having a nonroot end and $t(e)\le3$.

\begin{lemma}\label{rh:weighted}
If $v\notin X$ satisfies $d_G(v)+|N_G(v)\cap X|\le9$, then $v$ is incident with
an edge of $E_0$.
\end{lemma}

\begin{proof}
Suppose $t(vu)\ge4$ for every $u\in N_G(v)$. Put $H=G[N_G(v)]$,
$X_0=N_G(v)\cap X$ and $r=|X_0|$; then $X_0$ is independent, $v(H)+r\le9$,
$d_H(u)\ge4$ for $u\notin X_0$, and $d_H(x)\ge5-r$ for $x\in X_0$. Five disjoint paths in $G-v$ internally disjoint from $N_G(v)$ link $X$ to a
five-element subset $Z\subseteq N_G(v)$ containing $X_0$ (using trivial paths on
$X_0$). Applying Lemma~\ref{lem:star} to $(H,Z)$ gives a connected
set $C=(N_G(v)\setminus Z)\cup\{z\}$ ($z\in Z\setminus X_0$) adjacent to all
four vertices of $Z\setminus\{z\}$; taking $C$ and $\{v\}$ as helpers and
removing $z$ from its linkage path yields the helper property, a contradiction.
\end{proof}

With $m=|V(G)\setminus X|\ge4$, double-counting gives
\begin{equation}\label{rh:total-weight}
 \sum_{v\notin X}\bigl(d_G(v)+|N_G(v)\cap X|\bigr)=8m+4,
\end{equation}
so some nonroot has weight at most nine and $E_0\neq\varnothing$.

We finish with Mader's atom theorem~\cite[Theorem~5]{KS2017}: in a graph $Q$ of
connectivity $k$, for any family $\mathcal S$ of vertex sets, an
\emph{$\mathcal S$-fragment} is a nonempty proper union of components of $Q-T$
over $k$-cuts $T$ containing a member of $\mathcal S$, and an
\emph{$\mathcal S$-atom} is an $\mathcal S$-fragment $A$ of minimum size. With
$T_A=N_Q(A)$ and $\overline A=V(Q)\setminus(A\cup T_A)$, if some $S\in\mathcal S$
and $k$-cut $T$ satisfy
\begin{equation}\label{rh:atom-hyp}
 S\subseteq T\setminus\overline A,\qquad A\cap T\ne\varnothing,
\end{equation}
then
\begin{equation}\label{rh:atom-conclusion}
 A\subseteq T,\qquad |A|\le\tfrac12|T\setminus T_A|.
\end{equation}

\begin{proof}[Proof of Theorem~\ref{thm:helper}]
Form an auxiliary graph $Q$ of connectivity five by adjoining $|V(G)|+1$ new
vertices $W$ anticomplete to $V(G)\setminus X$ and completing $X\cup W$ to a
clique, used solely to select an atom. Set $\mathcal S=\{V(e):e\in E_0\}$. By
Lemma~\ref{rh:blocker}, $Q$ contains $\mathcal S$-fragments of size at most
$m=|V(G)\setminus X|$; choose an $\mathcal S$-atom $A$, so $|A|\le m$. Since
$|W|>m$, $A$ cannot meet the clique $X\cup W$, so $A\subseteq V(G)\setminus X$
and $N_Q(A)=N_G(A)$. Moreover $N_G(A)\neq X$ (since $X$ contains no edge of
$E_0$), so $A$ is a proper root-free five-fragment of $G$ and $\rho_G(A)\le1$
by Lemma~\ref{rh:basic}(2). Lemma~\ref{rh:degree-six} gives
$\rho_G(A)\ge2|A|-\binom{|A|}{2}$, forcing $|A|\ge3$, while
\[
 \sum_{v\in A}\bigl(d_G(v)+|N_G(v)\cap N_G(A)|\bigr)=8|A|+2\rho_G(A)\le8|A|+2
\]
gives $v\in A$ with $d_G(v)+|N_G(v)\cap X|\le d_G(v)+|N_G(v)\cap N_G(A)|\le8$.
By Lemma~\ref{rh:weighted}, some $f\in E_0$ is incident with $v$, so
$V(f)\subseteq A\cup T_A$. Applying Lemma~\ref{rh:blocker} to $f$ yields a
five-cut $T$ of $Q$ with $V(f)\subseteq T\setminus\overline A$ and $v\in A\cap T$,
so~\eqref{rh:atom-hyp}--\eqref{rh:atom-conclusion} give $|A|\le5/2$, a contradiction.
\end{proof}

\section{Eliminating minimum degree six}\label{sec:global-terminal}

Before analysing our minimum counterexamples at $4n-7$ and $4n-8$ edges, we
establish three general lemmas that eliminate all five-cuts and resolve the
terminal degree-six and degree-seven cases whenever $\delta(G)\geq6$. Calling a
five-fragment \emph{heavy} if its density is at least two and \emph{low} if its
density is at most one, we first show that low fragments with interior degrees
at least six force edges in few triangles. Write $t(xy)=|N_G(x)\cap N_G(y)|$.

\begin{lemma}\label{gl:low-edge}
Let $G$ be a five-connected $\Kminus$-minor-free graph, and let $A$ be a proper
low five-fragment with boundary $S=N_G(A)$ and $m=10-e(G[S])$. If $d_G(v)\geq6$
for every $v\in A$ and the opposite side of $A$ has density at least
$\lceil(m+3)/2\rceil$, then $A$ meets an edge $e$ with $t(e)\leq3$.
\end{lemma}

\begin{proof}
Since $d_G(v)\geq6$ for all $v\in A$, we have
\[
 1\geq\rho_G(A)=\sum_{v\in A}d_G(v)-e(G[A])-4|A|\geq2|A|-\binom{|A|}{2},
\]
which forces $|A|\geq5$. Double-counting incident edges gives
\[
 \sum_{v\in A}\bigl(d_G(v)+|N_G(v)\cap S|\bigr)=8|A|+2\rho_G(A)\leq8|A|+2,
\]
so some $v\in A$ satisfies $d_G(v)+|N_G(v)\cap S|\leq8$. Suppose for a
contradiction that $t(vu)\geq4$ for every $u\in N_G(v)$. Let $H$ be $G[N_G(v)]$
with all edges inside $X_0=N_G(v)\cap S$ deleted; then $v(H)+|X_0|\leq8$,
$d_H(u)\geq4$ for $u\notin X_0$, and $d_H(x)\geq5-|X_0|$ for $x\in X_0$. Since
$(G[A\cup S],S)$ is internally five-connected, five disjoint paths in
$G[A\cup S]-v$ internally disjoint from $N_G(v)$ link $S$ to a five-element
subset $Z\subseteq N_G(v)$ containing $X_0$ (using trivial paths on $X_0$). Lemma~\ref{lem:star} applied to $(H,Z)$
gives a connected set $C=(N_G(v)\setminus Z)\cup\{z\}$ ($z\in Z\setminus X_0$)
adjacent to all of $Z\setminus\{z\}$; taking $C$ and $\{v\}$ as helpers and
trimming $z$ from its path yields a helper model on $(G[A\cup S],S)$. Since the
opposite side is internally five-connected of density at least
$\lceil(m+3)/2\rceil$, Corollary~\ref{thm:rooted-clique} supplies an $S$-rooted
$K_5$ there, and merging matching root branch sets yields a $\Kminus$ minor.
\end{proof}

Next we record the crossing-cut lemma in local form, requiring size bounds only
on the four open sides of the two cuts under consideration.

\begin{lemma}\label{gl:end}
Let $J$ be five-connected, let $A$ be a proper five-fragment with boundary
$S=N_J(A)$ and opposite side $C=V(J)\setminus(A\cup S)$, and let $e\in E(J)$
meet $A$ with $V(e)\subseteq A\cup S$. If $T$ is a five-cut containing $V(e)$
such that $J-T$ partitions into two anticomplete sets $B,D$ with
$|A|,|B|,|C|,|D|\geq4$, then
some proper five-fragment strictly contained in $A$ contains $V(e)$ in its
boundary.
\end{lemma}

\begin{proof}
Suppose no such proper subfragment of $A$ exists, and write
\[
 p=|A\cap T|,\quad s=|S\cap T|,\quad r=|C\cap T|,\quad
 u=|S\cap B|,\quad w=|S\cap D|.
\]
Then $p+s+r=u+s+w=5$, $p\geq1$, and $p+s\geq2$. If $A\cap B\neq\varnothing$,
its boundary lies in $(A\cap T)\cup(S\cap T)\cup(S\cap B)$, which contains
$V(e)$ and has size at least five since $C\cup D\neq\varnothing$. Equality
$p+s+u=5$ would make $A\cap B\subsetneq A$ a proper five-fragment (as
$|C|\geq4$) with $V(e)$ in its boundary; hence $p+s+u\geq6$, giving $p>w$ and
$u>r$. Then $|N_J(C\cap D)|\leq r+s+w=5+r-u<5$, forcing $C\cap D=\varnothing$.
Symmetrically, $A\cap D\neq\varnothing$ implies $p>u$, $w>r$ and
$C\cap B=\varnothing$.

Both $A$-corners cannot be nonempty, else $C\subseteq T$ gives $r=|C|\geq4$,
contradicting $p+s\geq2$. If only $A\cap B$ is nonempty, then $D=S\cap D$ gives
$w=|D|\geq4$, so $p>w$ forces $p=5$, $r=s=0$ and $u=5-w\leq1$, separating
$C=C\cap B$. Finally, if both $A$-corners are empty, then $A\subseteq T$ gives
$p=|A|\geq4$ and $r\leq1$; since $|C|\geq4$, one $C$-corner (say $C\cap B$) is
nonempty, forcing $r+s+u\geq5$ and hence $u\geq p\geq4$. Then $C\cap D$ must be
empty (else $w\geq4$, contradicting $u+w\leq5$), leaving $D=S\cap D$ of size
$w=|D|\geq4$, again contradicting $u+w\leq5$.
\end{proof}

To exclude degree six once six-connectivity is reached, we adapt the two-paths
argument of Norin and Totschnig~\cite[Section~3]{NT2025}, invoking the
disjoint-paths theorem of Robertson, Seymour and
Thomas~\cite[Theorem~(2.4)]{RST1993} (see also~\cite[Theorem~13]{NT2025}): for
four distinct ordered terminals in a graph $H'$, either disjoint paths join the
two opposite pairs, or $H'$ admits a separation $(A,B)$ of order at most three
with all four terminals in $A$ and $|B\setminus A|\geq2$, or $H'$ embeds in a
disc with the four terminals in cyclic order along its boundary.

\begin{lemma}\label{gl:degree-six-terminal}
Let $H$ be a six-connected $\Kminus$-minor-free graph on $n\geq9$ vertices in
which every edge satisfies $t(e)\geq4$. If $H$ has a vertex of degree six, then
$e(H)\leq4n-9$.
\end{lemma}

\begin{proof}
Let $d_H(v)=6$. Since $t(vu)\geq4$ for every $u\in N_H(v)$, the complement of
$H[N_H(v)]$ is a matching; label $N_H(v)=\{u_1,w_1,u_2,w_2,u_3,w_3\}$ so that
only the pairs $u_iw_i$ can be nonedges. No two pairs $u_iw_i$ admit disjoint
paths with interiors outside $N_H[v]$, as contracting each path interior into
one end would leave at most one missing edge among six branch sets on $N_H(v)$,
forming $\Kminus$ with $\{v\}$. Since $n\geq9$ and $H$ is six-connected, any
component outside $N_H[v]$ sees all six neighbours of $v$, so all three pairs
$u_iw_i$ must be nonedges. Moreover, some pair, say $u_1w_1$, has no common
neighbour outside $N_H[v]$: if all three pairs shared a unique exterior common
neighbour $x$, a component of $H-(N_H[v]\cup\{x\})$ would see at least five
vertices of $N_H(v)$ and route one pair while $x$ routed another.

Apply the two-paths theorem to $H'=H-\{v,u_1,w_1\}$ ($n'=n-3$ vertices) with
ordered terminals $u_2,u_3,w_2,w_3$. Disjoint crossing paths are excluded, and
a separation $(A,B)$ of order at most three would lift to the proper separation
$(A\cup\{v,u_1,w_1\},B\cup\{u_1,w_1\})$ of order at most five in $H$,
contradicting six-connectivity. Thus $H'$ embeds in a disc with the four
terminals on its boundary, giving $e(H')\leq3n'-7$. Since every vertex outside
$N_H[v]$ has at most one neighbour in $\{v,u_1,w_1\}$, each of
$u_2,w_2,u_3,w_3$ has three, and $\{v,u_1,w_1\}$ spans two edges, we obtain
\[
 e(H)\leq(3n'-7)+(n'-4)+12+2=4n-9.\qedhere
\]
\end{proof}

Combining these ingredients with Appendix~\ref{sec:finite} eliminates minimum
degree six uniformly across both the $4n-7$ and $4n-8$ regimes.

\begin{proposition}\label{gl:no-min-deg-six}
There is no five-connected $\Kminus$-minor-free graph $G$ on $n\geq9$ vertices
with $4n-8\leq e(G)<4n$ and $\delta(G)\geq6$ satisfying:
\begin{enumerate}
\item every proper five-separation with boundary $S$ and $m=10-e(G[S])$ has one
low side ($\rho\leq1$) and one heavy side of density at least
$\max\{2,m+1\}$;
\item no two disjoint, nonadjacent proper five-fragments are both heavy; and
\item every edge $e$ with $t(e)\leq3$ has both ends in some five-cut.
\end{enumerate}
\end{proposition}

\begin{proof}
Suppose such a graph $G$ exists. No five-cut $S$ induces a clique, else one
component of $G-S$ on each side together with the five singletons of $S$ would
form $\Kminus$; thus $m\geq1$ and $m+1\geq\lceil(m+3)/2\rceil$ at every proper
five-separation.

We first check that every proper five-fragment $A$ (with boundary $S$ and
opposite side $B$ of density $b$) satisfies $|A|\geq4$. Since $\delta(G)\geq6$,
$|A|=1$ is impossible, and for $h=|A|\in\{2,3\}$ we have
$a=\rho_G(A)\geq2h-\binom{h}{2}=3\geq2$, so $b\leq1$ and $a\geq m+1$ by (1). If
$h=2$, then $a=3$ and $m\leq2$; $G[A\cup S]$ contains $\Kminus$ when $m=1$,
while for $m=2$ contracting a component of $B$ into an end of one missing edge
of $S$ yields seven vertices with one nonedge. If $h=3$, then
$a+b=\rho(G)+10+m\geq m+2$, so $e(G[A\cup S])=12+a+(10-m)\geq24-b$. For
$b\leq0$, absorbing a component of $B$ into an end of a missing edge of $S$
gives an eight-vertex minor with at least $25$ edges (Lemma~\ref{eq:eight}).
For $b=1$, if $a\geq m+2$ then $e(G[A\cup S])=22+a-m\geq24$ and filling a
missing edge of $S$ via $B$ again gives at least $25$ edges; hence
$a=m+1\geq3$ and $m=a-1\geq2$. If two missing edges of $S$ share an end,
absorbing a component of $B$ there yields at least $25$ edges on eight
vertices. Otherwise the complement of $G[S]$ is a matching of size $m=2$,
so $a=3$, $G[A]=K_3$, and each vertex of $A$ has degree six (missing one
root of $S$). Filling one of the two missing edges of $S$ via $B$ (and
deleting surplus new edges) produces a $24$-edge eight-vertex minor whose
four-edge complement $D$ gives each vertex of $A$ degree one, ruling out
$C_4$. If two vertices of $A$ miss the same root, that root has degree at
least two in $D$, ruling out $4K_2$; if the three vertices of $A$ miss
distinct roots, at least one of the two missing edges of $S$ meets those
roots, and filling the other again leaves a vertex of degree two in $D$,
ruling out $4K_2$ and yielding $\Kminus$ by Lemma~\ref{eq:eight}.

Now put $\mathcal E=\{e\in E(G):t(e)\leq3\}$. If $G$ had a five-cut, its low
side would meet $\mathcal E$ by Lemma~\ref{gl:low-edge}, so (3) supplies low
five-fragments whose boundaries contain an edge of $\mathcal E$. Choose an
inclusion-minimal such low fragment $A$. By (2), no heavy five-fragment inside
$A$ can have an edge of $\mathcal E$ in its boundary either, whereas
Lemma~\ref{gl:low-edge} gives an edge $e\in\mathcal E$ meeting $A$ (hence in
$A\cup N_G(A)$), and (3) places $V(e)$ in a five-cut $T$. Since all proper
five-fragments have size at least four, this contradicts Lemma~\ref{gl:end}.

Therefore $G$ is six-connected, and (3) gives $t(e)\geq4$ for all $e\in E(G)$.
Since $\delta(G)\geq6$ and $e(G)<4n$, some vertex $v$ has degree six or seven.
Degree six contradicts Lemma~\ref{gl:degree-six-terminal} (as $e(G)\geq4n-8$).
If $d_G(v)=7$, then $\delta(G[N_G(v)])\geq4$; contracting one component of
$G-N_G[v]$ (adjacent to at least six vertices of $N_G(v)$ by six-connectivity)
and deleting any others yields a nine-vertex minor containing $\Kminus$ by
Lemma~\ref{lem:quotient}, a final contradiction.
\end{proof}

\section{The \texorpdfstring{$4$}{4}-bilight bound and six-colourability}\label{sec:global-orientations}

Suppose the upper bound of Theorem~\ref{thm:bilight} fails, and choose a
counterexample $G$ minimising $(v(G),e(G))$ lexicographically. Then $G$ is
$4$-bilight with $\rho(G)\geq-7$ and no $\Kminus$ minor, and $v(G)\geq9$ by
Lemma~\ref{eq:eight}. Moreover, Lemma~\ref{lem:reduction} implies immediately
that $G$ has no reducible fragment. For a separation $(A,B)$, write
$R_{A,B}=(G[B],A\cap B)$; for a fragment $A$, write $R_A=(G[A\cup N_G(A)],N_G(A))$.

\begin{lemma}\label{gl:orientations}
In the minimum counterexample $G$:
\begin{enumerate}
\item opposite any heavy side of a five-separation, the other side is
$4$-light;
\item every five-separation with boundary $X$ and $m=10-e(G[X])$ has one low
side and one heavy side of density at least $m+9+\rho(G)\geq m+2$;
\item there is no dense bifragment $(S,T)$ with boundaries of order at most
five in which every five-boundary member is heavy.
\end{enumerate}
\end{lemma}

\begin{proof}
Observe first that if a separation $(C,D)$ has order at most four with
$R_{C,D}$ $4$-light of nonpositive density and
$|(C\setminus D)\cup N_G(C\setminus D)|\geq3$, then $D$ cannot contain the
closed heavy side $B$ of a five-separation $(A,B)$ whose right side $R_{A,B}$
is $4$-light: discarding from $C\cap D$ the vertices with no neighbour in
$C\setminus D$ leaves $C'$ of size at least three, $(G[D],C'\cap D)$ stays
$4$-light of nonpositive density by root-forgetting~\cite[Observation~5.2]{DNR2026},
and applying Lemma~\ref{lem:extraction} to the helper model of
Theorem~\ref{thm:helper} in $R_{A,B}$ yields a reducible fragment of $G$.

For (1), if the side opposite a heavy side $R_{A,B}$ contained a positive
fragment $L\subseteq A\setminus B$ with $|N_G(L)|\leq4$, then $4$-bilightness
would make both $R_{A,B}$ and $R_{C,D}$ (for
$(C,D)=(L\cup N_G(L),V(G)\setminus L)$) $4$-light, with $\rho_4(R_{C,D})\leq0$
and $|L\cup N_G(L)|\geq6$, contradicting the observation above.

For (2), the side densities $a\geq b$ at $X$ satisfy
\begin{equation}\label{gl:density-sum}
 a+b=\rho(G)+20-e(G[X])=\rho(G)+10+m\geq m+3,
\end{equation}
so $a\geq\lceil(m+3)/2\rceil\geq2$. If $b\geq2$, both sides are $4$-light by
(1); gluing an $X$-rooted $K_5$ on the $a$-side
(Corollary~\ref{thm:rooted-clique}) to the two-helper model on the $b$-side
(Theorem~\ref{thm:helper}) gives $\Kminus$. Hence $b\leq1$ and~\eqref{gl:density-sum}
gives (2).

For (3), $4$-bilightness and (1) leave only the case of two heavy
five-fragments $S,T$. Both $R_S$ and $R_T$ are $4$-light by (1). Five disjoint
paths join $N_G(S)$ to $N_G(T)$ outside $S\cup T$: otherwise Menger's theorem
gives a separation $(C,D)$ of order at most four with $S\cup N_G(S)\subseteq C$
and $T\cup N_G(T)\subseteq D$; dropping vertices of $C\cap D$ with no neighbour
in $D\setminus C$ embeds $R_{C,D}$ inside the $4$-light side opposite $R_S$,
giving nonpositive density and contradicting the initial observation on $R_T$.
Linking the helper model of $R_S$ to the rooted $K_5$ of $R_T$ along these five
paths produces $\Kminus$.
\end{proof}

\begin{lemma}\label{gl:exact-density}
We have $e(G)=4v(G)-7$, $\delta(G)\geq5$, and $G$ is five-connected.
\end{lemma}

\begin{proof}
If $\rho(G)\geq-6$, deleting an edge $uv$ produces a dense bifragment $(S,T)$ in
$J=G-uv$ with boundaries at most four; relabel so that $u\in S$,
$v\notin S\cup N_J(S)$, and $|N_G(S)|\geq|N_G(T)|$ if $v\in T$. Then
$\rho_G(S)\geq2$ and $|S|\geq2$. With $S'=S\setminus\{u\}$, $(S',T)$ is
nonadjacent in $G$ and $\rho_G(S')=\rho_G(S)+4-e_G(\{u\},N_G(S))$. If
$|N_G(S)|\leq4$, then $\rho_G(S')\geq\rho_G(S)>0$ violates $4$-bilightness; if
$|N_G(S)|=5$, then $S$ is proper (as $|T|\geq2$ and $T\setminus\{v\}\neq\varnothing$),
Lemma~\ref{gl:orientations}(2) with $\rho(G)\geq-6$ gives $\rho_G(S)\geq3$, so
$\rho_G(S')\geq2$ and $(S',T)$ violates Lemma~\ref{gl:orientations}(3). Thus
$e(G)=4v(G)-7$.

Deleting a vertex of degree at most four preserves $\rho\geq-7$ and $v\geq8$,
and any dense small-boundary bifragment in the deletion lifts to violate
Lemma~\ref{gl:orientations}(3), so $\delta(G)\geq5$. If $G$ had connectivity
$k\leq4$ with minimum cut $S$, $4$-bilightness would select a component $A$ of
$G-S$ with $\rho_G(A)\leq0$; $(G[A\cup S],S)$ is internally $k$-connected with
nonroot degrees at least five (and $|A|\geq2$ when $k=4$, $|V(G)\setminus A|\geq6$),
making $A$ reducible directly for $k\leq2$, by Lemma~\ref{lem:triangle} for
$k=3$, and by Lemma~\ref{lem:dart} for $k=4$, a contradiction.
\end{proof}

Note that for any edge $xy$ of a five-connected graph,
\begin{equation}\label{gl:contraction-density}
 \rho(G/xy)=\rho(G)+3-t(xy),
\end{equation}
and $G/xy$ is four-connected with every four-cut containing the merged vertex;
hence any dense small-boundary bifragment of $G/xy$ lifts to two disjoint,
nonadjacent proper five-fragments of $G$ of sizes at least two, each containing
both $x$ and $y$ in its boundary and increasing its density by its number of
common neighbours of $x$ and $y$.

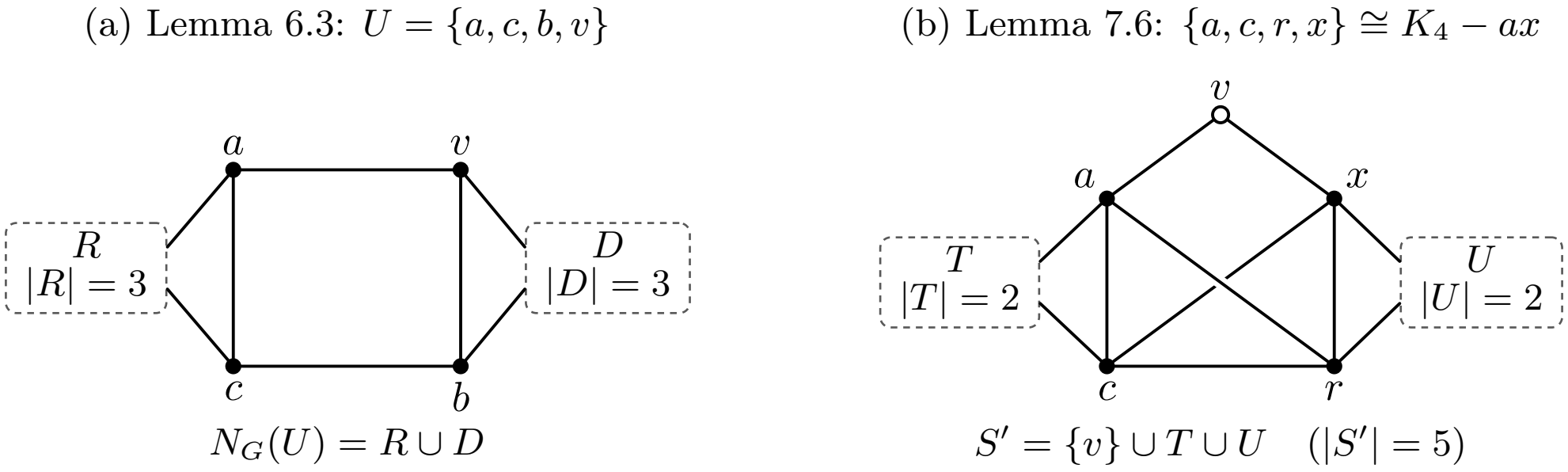
\begin{figure}[t]
  \centering
  \begin{tikzpicture}[
    edge/.style={line width=0.72pt, line cap=round},
    boundary/.style={draw=black!65, line width=0.5pt, rounded corners=2.5pt,
      dash pattern=on 1.6pt off 1.4pt, align=center,
      inner xsep=4.5pt, inner ysep=2pt, minimum width=32pt, font=\footnotesize},
    vertex label/.style={font=\small, inner sep=0pt},
    panel text/.style={font=\footnotesize, inner sep=0pt}
  ]
    \begin{scope}[xshift=-3.65cm]
      \coordinate (a) at (-0.95, 0.72);
      \coordinate (c) at (-0.95,-0.92);
      \coordinate (b) at ( 0.95,-0.92);
      \coordinate (v) at ( 0.95, 0.72);
      \node[boundary] (R) at (-2.18,-0.10) {$R$\\[-2pt]$|R|=3$};
      \node[boundary] (D) at ( 2.18,-0.10) {$D$\\[-2pt]$|D|=3$};

      \draw[edge] (a) -- (c) -- (b) -- (v) -- cycle;
      \draw[edge] (a) -- ([yshift=5pt]R.east) (c) -- ([yshift=-5pt]R.east)
                  (v) -- ([yshift=5pt]D.west) (b) -- ([yshift=-5pt]D.west);
      \foreach \u in {a,c,b,v}
        \fill (\u) circle[radius=1.9pt];
      \node[vertex label, above=3.5pt] at (a) {$a$};
      \node[vertex label, above=3.5pt] at (v) {$v$};
      \node[vertex label, below=3.5pt] at (c) {$c$};
      \node[vertex label, below=3.5pt] at (b) {$b$};

      \node[panel text] at (0, 1.92) {(a) Lemma~\ref{gl:degree-six}: $U=\{a,c,b,v\}$};
      \node[panel text] at (0,-1.58) {$N_G(U)=R\cup D$};
    \end{scope}

    \begin{scope}[xshift=3.65cm]
      \coordinate (a) at (-0.95, 0.48);
      \coordinate (c) at (-0.95,-0.92);
      \coordinate (r) at ( 0.95,-0.92);
      \coordinate (x) at ( 0.95, 0.48);
      \coordinate (v) at ( 0.00, 1.18);
      \node[boundary] (T) at (-2.18,-0.22) {$T$\\[-2pt]$|T|=2$};
      \node[boundary] (U) at ( 2.18,-0.22) {$U$\\[-2pt]$|U|=2$};

      \draw[edge] (a) -- (c) -- (r) -- (x);
      \draw[edge] (c) -- (x);
      \draw[white, line width=3.0pt] (-0.13,-0.124) -- (0.13,-0.316);
      \draw[edge] (a) -- (r);
      \draw[edge] (a) -- (v) -- (x);
      \draw[edge] (a) -- ([yshift=5pt]T.east) (c) -- ([yshift=-5pt]T.east)
                  (x) -- ([yshift=5pt]U.west) (r) -- ([yshift=-5pt]U.west);
      \foreach \u in {a,c,r,x}
        \fill (\u) circle[radius=1.9pt];
      \draw[edge, fill=white] (v) circle[radius=1.9pt];
      \node[vertex label, above left=2.5pt] at (a) {$a$};
      \node[vertex label, above right=2.5pt] at (x) {$x$};
      \node[vertex label, below=3.5pt] at (c) {$c$};
      \node[vertex label, below=3.5pt] at (r) {$r$};
      \node[vertex label, above=3.5pt] at (v) {$v$};

      \node[panel text] at (0, 1.92) {(b) Lemma~\ref{eq:diamond}: $\{a,c,r,x\}\cong K_4-ax$};
      \node[panel text] at (0,-1.58) {$S'=\{v\}\cup T\cup U\quad(|S'|=5)$};
    \end{scope}
  \end{tikzpicture}
  \caption{Local degree-five configurations in~(a) Lemma~\ref{gl:degree-six}
    ($4n-7$) and~(b) Lemma~\ref{eq:diamond} ($4n-8$). Filled vertices have
    degree five in $G$, and lines to a dashed box indicate completeness to that
    subset. In~(a), the adjacent branch sets $\{a,v\}$ and $\{c,b\}$ each see
    $R\cup D$ (which may overlap); in~(b), $\{a,r\}$ and $\{c,x\}$ are adjacent
    and each sees all five vertices of $S'$.}\label{fig:deg5}
\end{figure}

\begin{lemma}\label{gl:degree-six}
We have $\delta(G)\geq6$.
\end{lemma}

\begin{proof}
Suppose $d_G(v)=5$. If $N_G(v)$ is a clique, $\{v\}$, the five singletons of
$N_G(v)$ and a component of $G-N_G[v]$ give $\Kminus$. Otherwise choose
nonadjacent $a,b\in N_G(v)$ and form the minor $J=G-v+ab$, with $\rho(J)=-7$.
A dense small-boundary bifragment $(Y,Z)$ of $J$ lifts to $G$ with
$\rho_G(Y)=\rho_J(Y)+e_G(\{v\},Y)-c$ ($c=1$ if $\{a,b\}\cap Y\neq\varnothing$,
$c=0$ otherwise), where $e_G(\{v\},Y)\geq|\{a,b\}\cap Y|\geq c$. By
Lemma~\ref{gl:orientations}(3), one member, say $Y$, has $|N_G(Y)|=5$ and
$\rho_G(Y)=\rho_J(Y)=e_G(\{v\},Y)=c=1$; relabelling $a,b$, $a$ is the unique
neighbour of $v$ in $Y$ and $b\in N_G(Y)\setminus\{v\}$. Since
$t(va)\leq3$ and $|Z|\geq2$, Lemma~\ref{lem:quasi} rules out $|Y|\geq3$, leaving
$Y=\{a,c\}$ with $ac,vb\in E(G)$, $d_G(a)=d_G(c)=5$, $N_G(a)=\{c,v\}\cup R$ and
$N_G(c)=\{a,b\}\cup R$ ($|R|=3$).

Contracting $ac$ ($t(ac)=3$) and lifting a density-one member $T$ via
Lemma~\ref{gl:orientations}(3) gives $T\cap R=\varnothing$, $v,b\in T$, and $v$
the unique neighbour of $a$ in $T$; Lemma~\ref{lem:quasi} on $av$ forces
$T=\{v,b\}$ with $d_G(b)=5$, $N_G(v)=\{a,b\}\cup D$ and $N_G(b)=\{c,v\}\cup D$
($|D|=3$). Thus $U=\{a,c,b,v\}$ induces a four-cycle with boundary $R\cup D$
(Figure~\ref{fig:deg5}(a)). If
$|R\cap D|\geq2$, $|N_G(U)|\leq4$ contradicts five-connectivity (as $v(G)\geq9$).
If $|R\cap D|=1$, then $|R\cup D|=5$, $\rho_G(U)=0$, and the opposite side $W$
has $\rho_G(W)=m+3\geq3$, supplying a rooted $K_5$ that combines with $\{a,v\}$
and $\{c,b\}$ to give $K_7$. Finally, if $R\cap D=\varnothing$, every five-cut
containing $a,v$ also contains $c,b$ (if $c$ missed the cut, all surviving
neighbours of $a$ would lie on $c$'s side, so removing $a$ from the cut would
leave a four-cut; similarly for $b,v$). Contracting $av$ ($t(av)=0$) lifts a
positive side $B$ containing a unique $r\in R$ and meeting $D$: $|B|=2$ would
bound $d_G(r)\leq4$ (as $r$ misses $b,v$), while $|B|\geq3$ makes $G/ar$
($t(ar)\leq3$) quasi-five-connected by Lemma~\ref{lem:quasi}, contradicting
minimality.
\end{proof}

\begin{proof}[Proof of Theorem~\ref{thm:bilight} and Theorem~\ref{thm:colour}]
In our minimum counterexample $G$, Lemmas~\ref{gl:orientations}--\ref{gl:degree-six}
and the contraction lift at~\eqref{gl:contraction-density} verify all
hypotheses of Proposition~\ref{gl:no-min-deg-six}, a contradiction. This proves
the $4n-7$ bound of Theorem~\ref{thm:bilight}.

For sharpness at $n\geq8$, adjoin $n-8$ independent vertices to $H=K_{2,2,2,2}$,
each adjacent to a fixed four-clique of $H$, giving $24+4(n-8)=4n-8$ edges. Any
added vertex has degree four (so cannot form a singleton bag of $\Kminus$) and
has clique neighbours inside any larger bag, so deleting it preserves bag
connectivity and contacts, reducing to Lemma~\ref{eq:eight}. Since subsets of
added vertices have density zero, both members of any candidate dense
bifragment must meet six-connected $H$ in nonempty anticomplete sets, each
having at least six external neighbours in $H$ alone; hence the graph is
$4$-bilight.

Finally, a minor-minimal non-six-colourable $\Kminus$-minor-free graph would be
seven-connected (hence $4$-bilight) with at least $4n-2$ edges
by~\cite[Theorem~1.6]{DNR2026}, contradicting Theorem~\ref{thm:bilight} and
establishing Theorem~\ref{thm:colour}.
\end{proof}

\section{The five-connected equality case}\label{sec:five-equality}

Put $O=K_{2,2,2,2}$. For the lower bound of Theorem~\ref{eq:five-connected-theorem},
observe that for every $n\geq6$ the join $L=K_3\vee C_{n-3}$ has $4n-9$ edges,
is five-connected (deleting at most four vertices either spares a universal
triangle vertex or deletes at most one vertex of $C_{n-3}$), and has no
$\Kminus$ minor: any seven-bag model places at least four connected branch sets
inside $C_{n-3}$, spanning at most four edges whereas any four vertices of
$\Kminus$ span at least five.

Suppose the first assertion of Theorem~\ref{eq:five-connected-theorem} fails,
and choose a five-connected counterexample $G\not\cong O$ of minimum order.
Since $e(G)\geq20=\binom{7}{2}-1$ forces $\Kminus$ at $v(G)=7$,
Lemma~\ref{eq:eight} and Theorem~\ref{thm:bilight} give $v(G)\geq9$ and
$e(G)=4v(G)-8$, so $\rho(G)=-8$.

\begin{lemma}\label{eq:split-o}
If $G'$ is five-connected with $e(G')\geq4v(G')-8$ and $G'/xy\cong O$, then
$G'$ contains a $\Kminus$ minor.
\end{lemma}

\begin{proof}
Let $w$ be the nonneighbour of the merged vertex in $O$, so neither $x$ nor $y$
sees $w$ in $G'$, and the remaining six vertices of $O$ form three pairs of
nonadjacent mates. Since $\delta(G')\geq5$, each of $x,y$ sees at least four of
those six vertices, while $e(G')=25+t(xy)\geq28$ gives $t(xy)\geq3$; thus one
end (say $x$) sees at least five of the six vertices (covering at least two full
pairs) and $y$ covers at least one pair. Absorbing one vertex from each of two
distinct fully covered pairs into $\{x\}$ and $\{y\}$, respectively, and keeping
the other five vertices of $O$ as singletons leaves only the third mate pair
nonadjacent.
\end{proof}

Consequently, every edge $xy\in E(G)$ with $t(xy)\leq3$ has both ends in some
five-cut; otherwise $G/xy$ would be five-connected with $\rho(G/xy)\geq-8$,
contradicting minimality and Lemma~\ref{eq:split-o}.

\subsection{Orienting five-cuts at equality}
For any five-cut $S$ partitioning $V(G)\setminus S$ into nonempty anticomplete
sets $A,B$, both $(G[A\cup S],S)$ and $(G[B\cup S],S)$ are internally
five-connected (hence $4$-light). Letting $F$ be the complement of $G[S]$ and
$m=e(F)$, the densities $a=\rho_G(A)$ and $b=\rho_G(B)$ satisfy
\begin{equation}\label{eq:sum}
 a+b=\rho(G)+20-e(G[S])=m+2.
\end{equation}

\begin{lemma}\label{eq:orientation}
Every five-cut of $G$ has $m\geq1$, and for every partition into two open sides,
one side is low ($\rho\leq1$) and the other has density at least $m+1$.
\end{lemma}

\begin{proof}
If $m=0$, five singletons on $S$ and one component from each side give
$\Kminus$, ruling out $(a,b)=(1,1)$ as well. Suppose both sides are heavy, with
$a\geq b\geq2$. Side $B$ supplies the two-helper model of
Theorem~\ref{thm:helper}, so $G$ contains $\Kminus$ whenever side $A$ (of
density $a\geq\lceil(m+2)/2\rceil$) realises $F$. Comparing $\lceil(m+2)/2\rceil$
with Theorem~\ref{thm:rooted-targets},
\[
\renewcommand{\arraystretch}{1.18}
\setlength{\arraycolsep}{6pt}
\begin{array}{c|rrrrrrrrr}
m&2&3&4&5&6&7&8&9&10\\ \hline
\lceil(m+2)/2\rceil&2&3&3&4&4&5&5&6&6\\
\mathcal T_{\lceil(m+2)/2\rceil}&\mathcal S_{5,3}&\mathcal S_{5,4}^{-}&
\mathcal S_{5,4}^{-}&\mathcal S_{5,6}&\mathcal S_{5,6}&\mathcal S_{5,8}&
\mathcal S_{5,8}&\mathcal S_{5,9}&\mathcal S_{5,9}
\end{array}
\]
eliminates every case except the two balanced configurations $(m,F,a,b)=(4,K_3\mathbin{\dot\cup}K_2,3,3)$
and $(10,K_5,6,6)$, in both of which $A$ realises $F-f$ for every $f\in E(F)$.

In either balanced case, we claim that either $(G[B\cup S],S)$ realises $F$ or
some $f=xy\in E(F)$ admits two internally disjoint $x$--$y$ paths with interiors
in $B$. If $G[B]$ is disconnected, two components route every pair; if $G[B]$
is connected with a cutvertex, deleting from each of two leaf blocks of $G[B]$
its unique cutvertex of $G[B]$ leaves disjoint connected sets each seeing at
least four roots, hence sharing at least three roots, two of which span an edge
of $F$ since $\alpha(F)\leq2$. Since $b\geq3$ excludes $|B|=1$, we may assume
$G[B]$ is two-connected or $K_2$. Let $X\subseteq S$ be the triangle of $F$ when
$m=4$ and all of $S$ when $m=10$. If every root in $X$ has at least two
neighbours in $B$, any edge of $F[X]$ has two internally disjoint paths through
$B$. Otherwise some $x\in X$ has a unique neighbour $z\in B$; contracting $xz$
into $x$ preserves internal five-connectivity (with no parallel edges to
$B\setminus\{z\}$) and yields rooted density $b+3-c$, where
$c=|N_G(z)\cap(S\setminus\{x\})|$. Theorem~\ref{thm:rooted-targets} then
supplies the remaining edges of $F$: for $c\leq2$ the density rises to at least
$b+1$; for $c=3$ it remains $b$ while $z$ supplies at least one edge of $F$ at
$x$ (where $d_F(x)\geq2$), leaving at most $m-1$ edges; and for $c=4$ all
$d_F(x)$ edges at $x$ are supplied, leaving at most two or six edges at density
two or five.

If $B$ realises $F$, Theorem~\ref{thm:helper} on $A$ finishes. Otherwise choose
$f=xy\in E(F)$ routed by two internally disjoint paths through $B$, and use the
rooted $F-f$ model on $A$ to replace $A$ by edges on $S$ making $S$ induce
$K_5-f$. By Lemma~\ref{lem:cut-five-conn}(2), the resulting minor $J$
($v(J)=|B|+5<v(G)$) is five-connected, with $\rho(J)=b+9-20=b-11$. When $b=6$,
Theorem~\ref{thm:bilight} gives $\Kminus$. When $b=3$, $\rho(J)=-8$, so
minimality forces $J\cong O$: then $|B|=3$, $G[B]=K_3$, $x$ and $y$ are the
unique two roots complete to $B$, and each root in $S\setminus\{x,y\}$ has two
neighbours in $B$. Every $f'\in E(F)\setminus\{f\}$ therefore also has two
disjoint paths through $B$; repeating the substitution for $f'$ yields a
five-connected minor $J'$ in which the unique root pair complete to $B$ is still
$\{x,y\}$ rather than $V(f')$, so $J'\not\cong O$ and minimality yields $\Kminus$.
\end{proof}

By Lemma~\ref{eq:orientation} (since $m+1\geq\lceil(m+3)/2\rceil$ for $m\geq1$)
and a five-path Menger linkage between boundaries, no two disjoint, nonadjacent
proper five-fragments are both heavy.

\begin{lemma}\label{eq:two-components}
Deleting any five-cut $S$ of $G$ leaves exactly two components, and $\delta(G)=5$.
\end{lemma}

\begin{proof}
A low side of $S$ cannot contain two components (which would pair with an
$S$-rooted $K_5$ on the heavy opposite side to give $\Kminus$), ruling out four
or more components; if $G-S$ had three components, each single component would
be low and each pair heavy, forcing all three densities to equal one and $m=1$
by~\eqref{eq:sum}, where absorbing one component into an end of the missing edge
gives $\Kminus$. Finally, Proposition~\ref{gl:no-min-deg-six} rules out
$\delta(G)\geq6$, forcing $\delta(G)=5$.
\end{proof}

\subsection{Degree-five neighbourhoods and high-gain contractions}

\begin{lemma}\label{eq:main-reduction}
For every vertex $v$ of degree five in $G$, the missing edges on $S=N_G(v)$
neither share a common endpoint nor form a matching.
\end{lemma}

\begin{proof}
Put $B=V(G)\setminus N_G[v]$, and let $F$ be the complement of $G[S]$, with
$e(F)=m\geq1$. If all edges of $F$ meet a root $x\in S$, contracting $vx$
($t(vx)=4-d_F(x)\leq3$) makes $S$ a clique, yielding a five-connected minor
by Lemma~\ref{lem:cut-five-conn}(1), a contradiction. It remains to exclude
$F=2K_2\mathbin{\dot\cup}K_1$. If one missing pair $xy$ has two internally
disjoint paths through $B$, contracting $v$ into an end of the other missing
pair ($t=3$) leaves $K_5-xy$ on $S$ and yields a five-connected minor by
Lemma~\ref{lem:cut-five-conn}(2). Otherwise $G[B]$ is connected (by
Lemma~\ref{eq:two-components}), and Menger's theorem gives $z\in B$ separating
the ends of a missing pair $xy$ in $G[B\cup\{x,y\}]$. Every component of
$G[B]-z$ misses $x$ or $y$ and thus sees all three roots of $S\setminus\{x,y\}$;
if $G[B]-z$ had two components, they would route the other missing pair, so
$G[B]-z$ is connected and one of $x,y$, say $x$, has $z$ as its unique neighbour
in $B$. Since $|B|=v(G)-6\geq3$, contracting $xz$ into $x$ ($t(xz)\leq3$, keeping
$v$) gives a five-connected minor by Lemma~\ref{lem:cut-five-conn}(3), a
contradiction.
\end{proof}

\begin{lemma}\label{eq:two-vertices}
Every proper five-fragment of order two in $G$ has density one and consists of
two adjacent degree-five vertices sharing three common neighbours.
\end{lemma}

\begin{proof}
If a two-vertex proper five-fragment $Y$ were heavy, Lemma~\ref{eq:orientation}
would give $\rho_G(Y)\geq m+1$ ($m\geq1$), spanning at least $8+(m+1)+(10-m)=19$
edges on $Y\cup N_G(Y)$, so absorbing the opposite component into an end of a
missing boundary edge would yield $\Kminus$. Thus $\rho_G(Y)\leq1$, and
$\delta(G)=5$ forces an edge of degree-five vertices sharing three neighbours.
\end{proof}

Whenever $e=xy\in E(G)$ satisfies $t(e)\leq2$, we have $\rho(G/e)\geq-7$; by
Theorem~\ref{thm:bilight}, a dense small-boundary bifragment of $G/e$ lifts to
disjoint, nonadjacent proper five-fragments $Y,Z$ of $G$ of sizes at least two
with $\{x,y\}\subseteq N_G(Y)\cap N_G(Z)$, at least one of which is low of
density one and avoids $N_G(x)\cap N_G(y)$.

\begin{lemma}\label{eq:diamond}
Every vertex $v$ of degree five in $G$ satisfies $\Delta(G[N_G(v)])\leq1$.
\end{lemma}

\begin{proof}
Put $S=N_G(v)$ and let $F$ be the complement of $G[S]$. Call $x\in S$
\emph{eligible} if $d_F(x)\geq2$, so $t(vx)=4-d_F(x)\leq2$. For any eligible $x$
and any lifted bifragment $Y,Z$ of $G/vx$ (with $Y$ low), the sets $P=S\cap Y$
and $Q=S\cap Z$ are nonempty, disjoint and anticomplete subsets of
$S\setminus\{x\}$, with $P$ also missing $x$ in $G$.

We claim that $|P|=|Q|=2$. Suppose instead that $|P|=1$ or $|Q|=1$. If
$P=\{a\}$, then $a$ misses both $x$ and the nonempty set $Q$, giving
$d_F(a)\geq2$; otherwise $|P|\geq2$ and $Q=\{a\}$ misses all of $P$, again
giving $d_F(a)\geq2$. Thus some side, relabelled $Y$, satisfies $S\cap Y=\{a\}$
and $t(va)=4-d_F(a)\leq2$. If $|Y|\geq3$,
Lemma~\ref{lem:quasi} makes $G/va$ quasi-five-connected (hence $4$-bilight) with
$\rho(G/va)\geq-7$, contradicting Theorem~\ref{thm:bilight}. Thus $|Y|=2$; by
Lemma~\ref{eq:two-vertices}, $Y=\{a,c\}$ is low (so $ax\notin E(G)$ and $x$ sees
$c$), with $d_G(a)=d_G(c)=5$, $N_G(a)=\{v,c\}\cup R$ and $N_G(c)=\{a,x\}\cup R$
($|R|=3$).

Applying the same contraction argument to $G/va$ with $a$ in place of $v$ gives
lifted fragments $Y',Z'$ avoiding $c$ (since $c$ is complete to $R$, whereas $a$
must meet both $Y'$ and $Z'$ inside $R$); thus $|R|=3$ forces a unique
$a$-neighbour $r\in R$ on one side (selecting the low side if both
$R$-intersections are singletons, so $r$ misses at least two vertices of
$N_G(a)$ and $t(ar)\leq2$), which again must be a two-vertex low side
$\{r,d\}$ with $r\in R$, $d\in N_G(v)$, and $vr,ad\notin E(G)$. By
Lemma~\ref{eq:two-vertices}, $r$ and $d$ share three common neighbours outside
$\{a,v\}$; since $c\in N_G(r)\setminus\{a,v\}$, we have $cd\in E(G)$, and since
every vertex of $R$ sees $a$ whereas $d$ does not, $N_G(c)=\{a,x\}\cup R$ forces
$d=x$. Writing $T=R\setminus\{r\}$ and $U=(N_G(r)\cap N_G(x))\setminus\{c\}$,
the diamond $\{a,c,r,x\}$ ($K_4-ax$, degree five at each vertex; Figure~\ref{fig:deg5}(b))
has boundary $S'=\{v\}\cup T\cup U$. Five-connectivity (with $v(G)\geq9$) forces $T\cap U=\varnothing$, so
$|S'|=5$ and $\rho_G(\{a,c,r,x\})=15-16=-1$. Its opposite side is nonempty
(since $15+e(G[S'])\leq25<4v(G)-8$) and by~\eqref{eq:sum} has density $m'+3$,
supplying an $S'$-rooted $K_5$ that combines with $\{a,r\}$ and $\{c,x\}$ to
form $K_7$, a contradiction.

Thus $|P|=|Q|=2$ for every eligible $x$, so $\Delta(G[S]-x)\leq1$ and the two
roots on the low side also satisfy $d_F\geq3$. Since Lemma~\ref{eq:main-reduction}
provides at least one eligible $x$, at least three roots in $S$ satisfy
$d_F\geq2$; deleting a distinct eligible root rules out $\Delta(G[S])\geq3$,
making all five roots eligible, and deleting a nonneighbour then rules out
degree two in $G[S]$ as well.
\end{proof}

\subsection{Eliminating the remaining five-cuts}

\begin{proof}[Proof of Theorem~\ref{eq:five-connected-theorem}]
We first check that every nonsingleton proper five-fragment $B$ has $|B|\geq4$.
Lemma~\ref{eq:two-vertices} and Lemma~\ref{eq:diamond} exclude $|B|=2$. If
$|B|=3$, then $G[B]$ is connected by Lemma~\ref{eq:two-components}: if every
vertex of $B$ has degree at least six, the $h=3$ calculation in the proof of
Proposition~\ref{gl:no-min-deg-six} (which uses $\delta\geq6$ only on $B$) gives
$\Kminus$; if $B$ contains a degree-five vertex $v$, whether $G[B]$ is $K_3$ or
$P_3$, pigeonhole on root neighbours gives an edge of $G[B]$ at $v$ with
$t\geq2$, contradicting Lemma~\ref{eq:diamond}.

Let $\mathcal E=\{e\in E(G):t(e)\leq3\}$. By Lemma~\ref{eq:two-components} and
Lemma~\ref{eq:diamond}, $G$ contains a degree-five vertex $v$, and since $5$ is
odd with $\Delta(G[N_G(v)])\leq1$, $v$ has an incident edge $vx$ with
$t(vx)=0$; lifting $G/vx$ supplies a nonsingleton low five-fragment whose
boundary contains $vx$. Choose an inclusion-minimal nonsingleton low
five-fragment $A$ whose boundary $S=N_G(A)$ contains both ends of an edge of
$\mathcal E$, and let $C$ be its opposite side; then $|A|,|C|\geq4$ (as $C$ is
heavy, hence nonsingleton), and no nonsingleton proper five-fragment strictly
inside $A$ has an edge of $\mathcal E$ in its boundary.

We select $e\in\mathcal E$ meeting $A$ with $V(e)\subseteq A\cup S$ and a
five-cut $L$ containing $V(e)$ whose two components in $G-L$ are nonsingletons
(hence of size at least four) such that no proper five-fragment strictly inside
$A$ has $V(e)$ in its boundary:
\begin{itemize}
\item If $A$ contains a degree-five vertex $v$, choose $e=vx$ with $t(vx)=0$; no
singleton five-fragment can have both $v$ and $x$ as neighbours, so any five-cut
$L$ containing $V(e)$ has nonsingleton components and no singleton inside $A$
has $V(e)$ in its boundary.
\item If every vertex of $A$ has degree at least six, $A$ contains no singleton
five-fragment at all, and Lemma~\ref{gl:low-edge} gives an edge
$az\in\mathcal E$ with $a\in A$. If $a,z$ have no common neighbour of degree
five, take $e=az$; if they share a degree-five common neighbour $w\in S$, take
$e=aw$, which satisfies $t(aw)\leq1$ by Lemma~\ref{eq:diamond} and therefore
lifts $G/aw$ to a five-cut $L$ separating two fragments of sizes at least two.
\end{itemize}
Applying Lemma~\ref{gl:end} to $A,S,C$ and $L$ yields the final contradiction.
\end{proof}

\appendix
\raggedbottom
\section{The degree-seven quotient lemma}\label{sec:finite}

\begin{lemma}\label{lem:quotient}
Let $R$ be a seven-vertex graph with $\delta(R)\geq4$. If $v$ is adjacent to
every vertex of $R$ and $c$ is adjacent to at least six vertices of $R$ (with no
edge $vc$ assumed), then the resulting nine-vertex graph contains a $\Kminus$
minor.
\end{lemma}

\begin{proof}
Deleting edges if necessary, assume $vc$ is absent, $c$ misses a single vertex
$x$ of $R$, and $F'=\overline{R}$ is edge-maximal subject to $\Delta(F')\leq2$.
Every component of $F'$ is a path or cycle, and maximality closes paths of order
at least three and merges multiple path components, leaving cycles plus at most
one $K_1$ or $K_2$:
\[
 C_7,\qquad C_4\mathbin{\dot\cup}C_3,\qquad C_6\mathbin{\dot\cup}K_1,\qquad
 C_3\mathbin{\dot\cup}C_3\mathbin{\dot\cup}K_1,\qquad C_5\mathbin{\dot\cup}K_2.
\]

\begin{samepage}
Labelling cycles consecutively on $\{0,\ldots,6\}$, there are nine orbits for
$x$ under $\operatorname{Aut}(F')$, covered by seven explicit models
(concatenated labels denote merged branch sets, e.g.\ $03=\{0,3\}$, $2v=\{2,v\}$):
\[
\renewcommand{\arraystretch}{1.16}
\setlength{\arraycolsep}{7pt}
\begin{array}{c|c|c|c}
F'&x&\text{seven branch sets}&\text{sole missing pair}\\
\hline
C_7(0,\ldots,6)&0&03,\,15,\,2,\,4,\,6,\,v,\,c&v:c\\
C_4(0,\ldots,3)\mathbin{\dot\cup}C_3(4,5,6)&0,4&04,\,1,\,25,\,3,\,6,\,v,\,c&v:c\\
C_6(0,\ldots,5)\mathbin{\dot\cup}K_1(6)&0&024,\,1,\,3,\,5,\,6,\,v,\,c&v:c\\
C_6(0,\ldots,5)\mathbin{\dot\cup}K_1(6)&6&02,\,1,\,3,\,4c,\,5,\,6,\,v&02:1\\
C_3(0,1,2)\mathbin{\dot\cup}C_3(3,4,5)\mathbin{\dot\cup}K_1(6)&0&03,\,14,\,2,\,5,\,6,\,v,\,c&v:c\\
C_3(0,1,2)\mathbin{\dot\cup}C_3(3,4,5)\mathbin{\dot\cup}K_1(6)&6&03,\,1c,\,2,\,4,\,5,\,6,\,v&4:5\\
C_5(0,\ldots,4)\mathbin{\dot\cup}K_2(5,6)&0,5&05,\,1,\,2v,\,3,\,4,\,6,\,c&3:4
\end{array}
\]
\end{samepage}
In each row the seven branch sets are disjoint and connected in $\overline{F'}$
(plus $v,c$), and every pair other than the listed pair is adjacent, yielding a
$\Kminus$ minor.
\end{proof}

\section*{Use of AI and formal verification}
During the preparation of this work the author used OpenAI Astra~6.2 and
Gemini~4 Carbon to explore proof strategies, check intermediate cases, and
assist with drafting and internal verification; the author verified all
proofs by hand, edited the exposition, and takes full responsibility for
the mathematical correctness and exposition of the manuscript, whose proofs
are human-readable and computation-free. A companion Lean~4 formalisation
available at
\href{https://github.com/cavit99/hadwiger-k7}{\texttt{github.com/cavit99/hadwiger-k7}}
verifies all main results of this paper (Theorems~\ref{thm:colour},
\ref{eq:five-connected-theorem}, \ref{thm:bilight} and~\ref{thm:helper},
together with both all-order sharpness families, finite vertex Menger and
Mader's atom theorem) with zero \texttt{sorry}s and zero custom axioms,
taking only the cited external literature results as explicit theorem
parameters (and using Lean's native evaluation for three finite certificate
checks in Lemmas~\ref{eq:eight} and~\ref{lem:quotient}).

\bibliographystyle{amsplain}
\begingroup
\raggedright
\bibliography{references}
\endgroup
\end{document}